\documentclass[11pt,reqno]{amsart}
\usepackage[T1]{fontenc}
\usepackage{lmodern,amsmath,amssymb,amsthm,mathtools,microtype}
\usepackage[margin=1.15in]{geometry}
\usepackage[hidelinks]{hyperref}
\usepackage{comment}

\numberwithin{equation}{section}

\newtheorem{theorem}{Theorem}[section]
\newtheorem{lemma}[theorem]{Lemma}
\newtheorem{proposition}[theorem]{Proposition}

\theoremstyle{definition}
\newtheorem{definition}[theorem]{Definition}
\theoremstyle{remark}
\newtheorem{remark}[theorem]{Remark}
\newcommand{\R}{\mathbb R}
\newcommand{\Rn}{\mathbb R^n}
\newcommand{\Rbar}{\overline{\mathbb R}^{\,n}}
\newcommand{\Bn}{\mathbb B^n}
\newcommand{\Sn}{\mathbb S^{n-1}}
\newcommand{\dist}{\operatorname{dist}}
\newcommand{\capn}{\operatorname{cap}_n}
\newcommand{\Mod}{\operatorname{Mod}_n}
\newcommand{\gradS}{\nabla_{\mathbb S}}
\newcommand{\dd}{\,\mathrm d}
\newcommand{\energy}{\mathcal I}
\newcommand{\classA}{\mathcal A}
\newcommand{\cyl}{\mathcal C}
\newcommand{\lamP}{\lambda^{\mathrm{path}}}
\newcommand{\lamR}{\lambda^{\mathrm{rel}}}
\newcommand{\ee}{\varepsilon}

\title[Isometries of the Ferrand $\lambda$-metric]{On the Conformality of Isometries of Ferrand's Conformally Invariant Metric}
\author{Xiaohui Zhang}
\address{School of Science, Zhejiang Sci-Tech University}
\email{xiaohui.zhang@zstu.edu.cn}
\date{}

\begin{document}

\begin{abstract}
We prove that a $\lambda$-isometric homeomorphism between proper subdomains of $\R^n$, $n\geq2$, is conformal,
thus resolving the conjecture of Ferrand, Martin and Vuorinen. To this end, we study the change of $\lambda_D(x,y)$
when $y$ is moved along a small sphere centered at $x$ or along a ray starting at $x$.
The estimates for these two changes enable us to prove that the linear dilatation of the mapping is one.
\end{abstract}


%=============time stamp==========================
\newcounter{minutes}\setcounter{minutes}{\time}
\divide\time by 60
\newcounter{hours}\setcounter{hours}{\time}
\multiply\time by 60 \addtocounter{minutes}{-\time}
%%%%%
\def\thefootnote{}
\footnotetext{
\texttt{\tiny File:~\jobname .tex,
          printed: \number\year-\number\month-\number\day,
          \thehours.\ifnum\theminutes<10{0}\fi\theminutes}
}
\makeatletter\def\thefootnote{\@arabic\c@footnote}\makeatother
%==================================================

\maketitle

\section{Introduction}

The conformal invariant $\lambda$ was introduced by J.~Lelong-Ferrand in the setting of noncompact Riemannian manifolds \cite{Ferrand1973,Ferrand1997}.
In the case of a proper subdomain $D$ of $\Rn$, $n\geq2$, the invariant is defined by
\[
 \lambda_D(x,y)=\inf_{C_x,C_y} \Mod(\Delta(C_x,C_y;D)),
 \qquad x,y\in D,\quad x\ne y,
\]
where $\Mod$ denotes the $n$-modulus and $C_z$ is a curve in $D$ joining $z$ to the boundary of $D$.
There is also a definition in terms of relative continua and capacity. We recall these two definitions in Section~\ref{sec:prelim}.
The arguments below apply to both of them.

In \cite{FMV}, Ferrand, Martin and Vuorinen studied mappings satisfying Lipschitz conditions in the conformally invariant metrics.
A question raised in their paper \cite[p.~200]{FMV} is whether a $\lambda$-isometry between general proper subdomains of $\Rn$ is conformal.
For the unit ball, it is well known that
\begin{equation*}
 \lambda_{\Bn}(x,y)=\frac12\tau_n \left(\sinh^2\frac{\rho_{\Bn}(x,y)}2\right),\qquad x\ne y,
\end{equation*}
where $\rho_{\Bn}$ is the hyperbolic metric and $\tau_n$ is the capacity of the Teichm\"uller condenser \cite{Vuorinen1988,KVZ}.
Since $\tau_n$ is strictly decreasing, a $\lambda$-isometry of the unit ball onto itself is an isometry in the hyperbolic metric and hence is conformal.
By the Riemann mapping theorem one obtains the corresponding result for simply connected plane domains conformally equivalent to the unit disk.
In \cite[Theorem~1.1]{KVZ}, Kl\'en, Vuorinen and Zhang proved that a $\lambda$-isometry is quasiconformal with linear dilatation $H(f)\leq256$.
In \cite[Theorem~1.2]{KVZ} they also proved the conjecture in the particular case of punctured space.

In this paper, we shall prove that Kl\'en, Vuorinen and Zhang's bound $256$ for the linear dilatation of the $\lambda$-isometries can be replaced by $1$,
with no further restrictions on the domains. This resolves the conjecture raised by Ferrand, Martin and Vuorinen in 1991 \cite{FMV}.
To this end we study the change of $\lambda_D(x,y)$ when $y$ is moved along a small sphere centered at $x$ or along a ray starting at $x$.
The estimates for these two changes enable us to prove that the linear dilatation of the mapping is one.

Our main results are as follows.

\begin{theorem}\label{thm:main}
Let $D,D'\subsetneq\Rn$ be domains, $n\geq2$, and let $f:D\to D'$ be a homeomorphism satisfying
\begin{equation}\label{eq:isometry}
 \lambda_{D'}(f(x),f(y))=\lambda_D(x,y)
\end{equation}
for all $x,y\in D$. Then the linear dilatation
\begin{equation*}
 H(x,f)=1\quad\text{for every }x\in D,\qquad H(f)=1.
\end{equation*}
Consequently, $f$ is conformal, with orientation reversal allowed. If $n\geq3$, $f$ is the restriction of a M\"obius transformation of $\Rbar$.
\end{theorem}

Here $\lambda$ is defined by either of the two definitions in Section~\ref{sec:prelim}, with the same definition in $D$ and $D'$.

To prove Theorem~\ref{thm:main}, we shall study the behavior of $\lambda_D(x,y)$ when $y$ tends to $x$.
Let $\omega_k=\mathcal H^k(\mathbb S^k)$, $\omega_0=2$, and put
\begin{equation}\label{eq:cn}
 c_n=\omega_{n-2} \left(\int_0^\pi(\sin t)^{-\frac{n-2}{n-1}}\dd t\right)^{1-n}.
\end{equation}
Since $(n-2)/(n-1)<1$, the integral in \eqref{eq:cn} is finite. For $n=2$, $c_2=2/\pi$. We shall prove the following local difference asymptotic.

\begin{theorem}\label{thm:asymptotic}
Fix $0<a_-\leq a_+<\infty$. There exist constants $C=C(n,a_-,a_+)$ and $L_0=L_0(n,a_-,a_+)$ such that for every proper domain $D\subsetneq\Rn$,
$x\in D$, $u,v\in\Sn$, $a\in[a_-,a_+]$, and $r>0$ satisfying
\[
 d=d_D(x)=\dist(x,\partial D),\qquad
 L=\log\frac{d}{4r}\geq L_0,
\]
one has $x+ru,x+arv\in D$ and
\begin{equation}\label{eq:asymptotic}
 \left|\lambda_D(x,x+arv)-\lambda_D(x,x+ru)
            +c_n\log a\right|\leq C L^{-1/2}.
\end{equation}
If $v=u$, the stronger estimate
\begin{equation}\label{eq:radialintro}
 \left|\lambda_D(x,x+aru)-\lambda_D(x,x+ru)
            +c_n\log a\right|\leq C L^{-1}
\end{equation}
holds.
\end{theorem}

Explicit choices of $C$ and $L_0$ are given in \eqref{eq:mainconstants}.
Both estimates apply to the two formulations of $\lambda$ specified in \ref{def:2forms}.
In particular, taking $a=1$ in \eqref{eq:asymptotic}, we have
\begin{equation*}
 \sup_{u,v\in\Sn}
 |\lambda_D(x,x+ru)-\lambda_D(x,x+rv)|\longrightarrow0
 \qquad(r\downarrow0).
\end{equation*}

The proof is based on the following observation. In logarithmic polar coordinates the energy in an annulus of logarithmic length $L$ is at least $c_nL$.
For potentials with energies close to $\lambda_D(x,y)$, the difference between the total energy and $c_nL$ is bounded.
We use this fact to estimate the effect of a rotation and a change of scale on the energy. Theorem~\ref{thm:asymptotic} is proved by these two estimates,
and Theorem~\ref{thm:main} follows by considering the largest and the smallest values of $|f(x)-f(y)|$ on a small sphere.

\section{Notation and preliminaries}\label{sec:prelim}

Throughout the paper, $D$ denotes a proper subdomain of $\Rn$, $n\geq2$. We write
\[
 B(x,r)=\{z\in\Rn:|z-x|<r\}\quad\mbox{and}\quad S(x,r)=\partial B(x,r)
\]
for the Euclidean ball and its boundary, respectively.
The one-point compactification of $\Rn$ is $\Rbar$. When discussing paths to the boundary we take the boundary in $\Rbar$,
so that an unbounded ray may end at infinity. For $x\in D$, $d_D(x)$ always denotes the Euclidean distance to the finite boundary.
This distance is strictly positive and finite for a proper Euclidean domain.

\subsection{Curve families and conformal modulus}
For $E,F\subset D$, we write $\Delta(E,F;D)$ for the family of continuous curves in $D$ joining a point of $E$ to a point of $F$,
with compact parameter interval and endpoints in $D$.

\begin{definition}
The conformal modulus, or $n$-modulus, of a curve family $\Gamma$ in $D$ is
\begin{equation*}
 \Mod(\Gamma)=\inf_{\rho\in\operatorname{adm}(\Gamma)} \int_D\rho^n\dd z,
\end{equation*}
where $\operatorname{adm}(\Gamma)$ is the set of all nonnegative Borel function $\rho:D\to[0,\infty]$ such that $\int_\gamma\rho\,\dd s\geq1$
for every locally rectifiable curve $\gamma\in\Gamma$. If $\operatorname{adm}(\Gamma)=\emptyset$, we define $\Mod(\Gamma)=\infty$.
\end{definition}

We shall use the following well-known properties of modulus, see \cite{Fuglede,Vaisala,Vuorinen1988}.
By definition, the modulus is an outer measure on the family of all curves in $\Rbar$.
A conformal homeomorphism preserves modulus, and a $K$-quasiconformal homeomorphism satisfies
\[
 K^{-1}\Mod(\Gamma)\leq\Mod(f\Gamma)\leq K\Mod(\Gamma)
\]
when $K$ is a common upper bound for its inner and outer dilatations.

\begin{proposition}\cite[Lemma 4.3.9]{GMP}\label{bg:continuity}
For increasing curve families $\Gamma_1\subset\Gamma_2\subset\cdots$,
\begin{equation}\label{eq:continuity}
 \Mod\left(\bigcup_{j=1}^\infty\Gamma_j\right)
       =\lim_{j\to\infty}\Mod(\Gamma_j).
\end{equation}
\end{proposition}

\subsection{Variational capacity}
Set
\[
 \mathcal H(D)= \{u\in C(D)\cap W^{1,n}_{\mathrm{loc}}(D):
       \nabla u\in L^n(D)\},\qquad  \energy(u,D)=\int_D|\nabla u|^n\dd z.
\]
For relatively closed $E,F\subset D$, denote $\classA(E,F;D)=\{u\in\mathcal H(D):0\leq u\leq1,\, u|_E=0,\, u|_F=1\}$.
The capacity is defined as
\begin{align*}
 \capn(E,F;D)=\inf_{u\in\classA(E,F;D)}\energy(u,D).
\end{align*}
The capacity is infinite if the admissible class is empty, in particular if the plates intersect.
Truncation of $u$ to $[0,1]$ does not increase the energy.

\begin{proposition}\label{bg:capmod}
For disjoint nonempty compact subsets $E,F\subset D$,
\begin{equation}\label{eq:capmod}
 \capn(E,F;D)=\Mod(\Delta(E,F;D)).
\end{equation}
\end{proposition}

For this form of the modulus--capacity theorem see \cite[Section~2.D]{BH} and \cite[Proposition~2.17]{HK}.
In particular, when the modulus is finite, one can choose a continuous admissible potential with energy within any positive tolerance of it.

\subsection{Two formulations of the invariant}\label{def:2forms}

\begin{definition}[Boundary-path formulation]\label{def:path}
A boundary path starting at $x\in D$ is a continuous map $\gamma:[0,1]\to\Rbar$ such that $\gamma(0)=x$, $\gamma([0,1))\subset D$, and $\gamma(1)\in\partial_{\Rbar}D$.
Its interior trajectory $C_x=\gamma([0,1))$ is the plate. For $x\ne y$ define
\begin{equation}\label{eq:path}
 \lamP_D(x,y)=\inf_{C_x,C_y} \Mod(\Delta(C_x,C_y;D)),
\end{equation}
where the infimum is taken over boundary paths from $x$ and $y$ with disjoint interior trajectories.
\end{definition}
With the above convention on the boundary, this is the definition in \cite{KVZ}.
One may also use paths leaving every compact subset of $D$ without requiring the existence of a boundary endpoint.
The paths used in the proof of the upper estimate will have endpoints on $\partial_{\Rbar}D$.

It causes no loss to exclude intersecting interior trajectories since the modulus of intersecting boundary paths is infinite.

\begin{definition}[Relative-continuum formulation]\label{def:relative}
A connected relative continuum in $D$ is a nonempty, relatively closed, connected subset of $D$ that is not compact in $D$.
For $x\ne y$, put
\begin{equation}\label{eq:relative}
 \lamR_D(x,y)=\inf_{C_x,C_y}\capn(C_x,C_y;D),
\end{equation}
where $C_x, C_y$ range over connected relative continua through $x,y$, respectively.
\end{definition}
Ferrand's general relative continua are closed subsets of the manifold having no compact connected component.
It is noticed that the defining infimum is unchanged by restriction to connected relative continua \cite[Sections~1 and 5]{Ferrand1997}.

\begin{remark}
For the distinction between the two definitions of $\lambda$, see \cite[Section~5, p.~48]{Ferrand1997}.
We do not assume that these two definitions are equivalent.
For relative continua we use the variational definition, and for paths we use an exhaustion by compact sets.
From now on, $\lambda_D$ denotes either \eqref{eq:path} or \eqref{eq:relative}, with one fixed choice throughout a given statement.
\end{remark}

\begin{proposition}\label{bg:metric}
For the relative-continuum invariant on a proper Euclidean domain, the function
\[
 d_{\lambda,D}(x,y)=
 \begin{cases}
 \lambda_D(x,y)^{1/(1-n)},&x\ne y,\\
 0,&x=y
 \end{cases}
\]
is a metric.
\end{proposition}

This is Ferrand's theorem \cite[Theorem A]{Ferrand1997}. It holds without a boundary regularity assumption.
The customary metric terminology for the path formulation also appears in \cite{FMV,KVZ}.
An isometry in this metric preserves $\lambda_D$, since $s\mapsto s^{1/(1-n)}$ is injective on $(0,\infty)$.
Below we use \eqref{eq:isometry}.

For completeness, we recall the definition of the dual invariant $\mu_D$ \cite{Vuorinen1988}
\[
 \mu_D(x,y)=\inf_{C_{x,y}}\Mod(\Delta(C_{x,y},\partial D;D)),
\]
where $C_{x,y}$ ranges over compact continua in $D$ containing both $x$ and $y$, and the boundary-reaching curve family is interpreted in the usual condenser sense.
Its metric property requires the appropriate nondegeneracy of boundary capacity. Its isometries have been studied by Betsakos and Pouliasis \cite{BP} for $n=2$,
and by Pouliasis and Solynin \cite{PS} and Zhang \cite{Z} for $n\ge3$.

\subsection{Compact exhaustion of boundary paths}
Let $C_x$ and $C_y$ be disjoint trajectories of the boundary paths $\gamma_x$ and $\gamma_y$, respectively. For $j\geq2$, put
\[
 E_j=\gamma_x([0,1-1/j]),\qquad
 F_j=\gamma_y([0,1-1/j]).
\]
Then $E_j$ and $F_j$ are compact subsets of $D$ and $E_j\uparrow C_x$, $F_j\uparrow C_y$.
Each joining curve with endpoints in the interior trajectories belongs to $\Delta(E_j,F_j;D)$ for all sufficiently large $j$.
By \eqref{eq:continuity} and \eqref{eq:capmod},
\begin{equation}\label{eq:exhaust}
 \Mod(\Delta(C_x,C_y;D))=\lim_{j\to\infty}\capn(E_j,F_j;D).
\end{equation}
The equality also applies after a bi-Lipschitz homeomorphism of $D$ that is the identity outside a compact subset: the transformed
initial compact pieces exhaust the transformed paths.

If the convention of joining curves also admits a curve ending at either specified boundary endpoint,
such curves have zero modulus. For a finite endpoint $q$, the density
\[
 \rho_q(z)=\frac{\mathbf 1_{\{0<|z-q|<1/2\}}}{|z-q|\log(1/|z-q|)}
\]
satisfies
\[
 \int_{\Rn}\rho_q^n\dd z =\omega_{n-1}\int_0^{1/2}\frac{\dd s}{s(\log(1/s))^n}=\frac{\omega_{n-1}}{(n-1)(\log2)^{n-1}}<\infty,
\]
\[
\int_\gamma\rho_q\dd s \geq\lim_{\eta\downarrow0}\int_\eta^{b}\frac{\dd s}{s\log(1/s)}=\lim_{\eta\downarrow0}\log\frac{\log(1/\eta)}{\log(1/b)}=+\infty
\]
for a locally rectifiable curve tending to $q$, with any sufficiently small $b>0$ attained by the curve.
Consequently,
\[
 0\leq\Mod(\Gamma_q)\leq\inf_{\epsilon>0}\epsilon^n\int_{\Rn}\rho_q^n\dd z=0 .
\]
The assertion at infinity follows by inversion or by the analogous exterior logarithmic density.
In \eqref{eq:exhaust} we use interior endpoints from the outset.

\subsection{Linear dilatation}
For a homeomorphism $f:D\to D'$ and $0<r<d_D(x)$, let
\begin{gather*}
 L_f(x,r)=\max_{|y-x|=r}|f(y)-f(x)|,\\
 l_f(x,r)=\min_{|y-x|=r}|f(y)-f(x)|,\\
 H(x,f)=\limsup_{r\downarrow0}\frac{L_f(x,r)}{l_f(x,r)},
 \qquad H(f)=\sup_{x\in D}H(x,f).
\end{gather*}
Compactness of the sphere and injectivity imply $0<l_f(x,r)\leq L_f(x,r)<\infty$.

\begin{proposition}[Metric characterization and rigidity]\label{bg:qc}
A homeomorphism between Euclidean domains with uniformly bounded linear dilatation is quasiconformal.
If its linear dilatation is one at every point, then it is conformal, allowing orientation reversal.
For $n\geq3$ it is a restriction of a M\"obius transformation.
\end{proposition}
For the classical metric characterization of quasiconformality and the rigidity of $1$-quasiconformal maps, the reader is referred to \cite{GMP,IwaniecMartin,Reshetnyak,Vaisala}.
The linear dilatation $H$ of a $K$-quasiconformal mapping admits an explicit bound in terms of its maximal dilatation $K$, and  $H$ tends to 1 as $K\to1$, see \cite{Seittenranta}.

\section{An energy inequality on spheres}\label{sec:sphere}

The antipodal spherical capacity computed in this section is not new.
It is a standard consequence of Gehring and Reshetnyak's classical theory of spherical condenser capacities \cite{Gehring, Reshetnyak} (see also \cite{HKV, Vaisala}).
We include a self-contained proof here because the exact value of $c_n$ ​and the $W^{1,n}$ regularity of $W_e$ are used repeatedly in the sequel,
and because the H\"older inequality argument along meridians is convenient to reference directly.

Since $n>\dim\Sn=n-1$, it follows from Morrey's inequality that a function $w\in W^{1,n}(\Sn)$ has a continuous representative.
We always use this representative. Let $\gradS$ denote the tangential weak gradient, and let $\dd\sigma$ be the spherical measure.
For a unit vector $e\in\Sn$, define $\theta_e(\zeta)=\arccos(-e\cdot\zeta)$ so that $\theta_e(-e)=0$ and $\theta_e(e)=\pi$.
Set
\begin{equation*}
 J_n=\int_0^\pi(\sin t)^{-\frac{n-2}{n-1}}\dd t
\end{equation*}
which is finite since the exponent is greater than $-1$, and set $c_n=\omega_{n-2}J_n^{\,1-n}$.

The following lemma gives the antipodal spherical capacity.

\begin{lemma}\label{lem:antipodal}
For every $e\in\Sn$,
\begin{equation*}
 \inf_{\substack{w\in W^{1,n}(\Sn)\\  w(-e)=0,\ w(e)=1}}
 \int_{\Sn}|\gradS w|^n\dd\sigma
 =c_n.
\end{equation*}
An extremal function is
\begin{equation}\label{eq:we}
 w_e(\zeta)=J_n^{-1}\int_0^{\theta_e(\zeta)}(\sin t)^{-\frac{n-2}{n-1}}\dd t.
\end{equation}
\end{lemma}

\begin{proof}
We use polar coordinates on the sphere with polar axis $-e$. Then $\zeta=-e\cos\theta+\eta\sin\theta$,
where $\eta\in\mathbb S^{n-2}\subset e^\perp$ and $0<\theta<\pi$.
The spherical area element is $(\sin\theta)^{n-2}\dd\theta\dd\sigma_{n-2}(\eta)$.
For almost every $\eta$, the restriction of $w$ to the meridian is locally absolutely continuous on $(0,\pi)$.
By the continuity of $w$ at the poles and the fundamental theorem of calculus on compact subintervals,
\[
 1=\lim_{\epsilon\downarrow0}
  \big(w(\pi-\epsilon,\eta)-w(\epsilon,\eta)\big)
 \leq\lim_{\epsilon\downarrow0}
     \int_\epsilon^{\pi-\epsilon}|\partial_\theta w|\dd\theta
 =\int_0^\pi|\partial_\theta w|\dd\theta .
\]
By H\"older's inequality with conjugate exponents $n$ and $n/(n-1)$,
\begin{align*}
 \int_0^\pi|\partial_\theta w|\dd\theta
 &= \int_0^\pi|\partial_\theta w|(\sin\theta)^{\frac{n-2}{n}}(\sin\theta)^{-\frac{n-2}{n}}\dd\theta\\
 &\leq \left(\int_0^\pi|\partial_\theta w|^n(\sin\theta)^{n-2}\dd\theta\right)^{1/n}J_n^{(n-1)/n}.
\end{align*}
Hence we have
\[
\int_0^\pi|\partial_\theta w|^n(\sin\theta)^{n-2}\dd\theta\ge J_n^{1-n}.
\]
Integration in $\eta$, together with $|\gradS w|\geq|\partial_\theta w|$, gives
\begin{align*}
\int_{\Sn}|\gradS w|^n\dd\sigma
&\ge \int_{\Sn}|\partial_\theta w|^n\dd\sigma\\
&=\int_{\mathbb{S}^{n-2}}\left(\int_0^\pi|\partial_\theta w|^n(\sin\theta)^{n-2}\dd\theta\right)\dd\sigma_{n-2}\\
&\ge\omega_{n-2}J_n^{1-n}.
\end{align*}
For $n=2$ the meridians are the two semicircles and the same calculation is the elementary one-dimensional inequality.

For the function $w_e$ in \eqref{eq:we}, we have the derivative $\partial_{\theta}w_e=J_n^{-1}(\sin\theta)^{-(n-2)/(n-1)}$ and all other angular derivatives vanish.
Then we obtain
\begin{align*}
 \int_{\Sn}|\gradS w_e|^n\dd\sigma=\frac{\omega_{n-2}}{J_n^n}\int_0^\pi(\sin\theta)^{-\frac{n-2}{n-1}}\dd\theta=\omega_{n-2}J_n^{1-n}.
\end{align*}
To verify the Sobolev regularity at the poles, let $m=(n-2)/(n-1)$ and, for $0<\epsilon<\pi/2$, set
\[
 \theta_\epsilon=\max\{\epsilon,\min\{\theta_e,\pi-\epsilon\}\},
 \qquad w_{e,\epsilon}=J_n^{-1}\int_0^{\theta_\epsilon}
                      (\sin t)^{-m}\dd t.
\]
Since $m<1$, $w_{e,\epsilon}\to w_e$ uniformly. Moreover, $w_{e,\epsilon}$ is Lipschitz and
\begin{gather*}
 \gradS w_{e,\epsilon}
 =J_n^{-1}\mathbf1_{\{\epsilon<\theta_e<\pi-\epsilon\}}(\sin\theta_e)^{-m}\gradS\theta_e,\\
 \int_{\Sn}\left|\gradS w_{e,\epsilon}-J_n^{-1}(\sin\theta_e)^{-m}\gradS\theta_e\right|^n\dd\sigma
   =2\omega_{n-2}J_n^{-n}\int_0^\epsilon(\sin\theta)^{-m}\dd\theta\longrightarrow0 .
\end{gather*}
Hence $w_e\in W^{1,n}(\Sn)$, with the stated energy. Note that for $n=2$ the derivative is constant.
For $n>2$, the singularities at the poles are integrable as shown above.
\end{proof}

\begin{remark}
For completeness, we express $c_n$ in terms of the gamma function.
By symmetry about $\pi/2$ and the substitution $s=\sin^2 t$, we have, with $m=(n-2)/(n-1)$,
\begin{align*}
 J_n&=2\int_0^{\pi/2}(\sin t)^{-m}\dd t\\
 &=\int_0^1s^{-(m+1)/2}(1-s)^{-1/2}\dd s\\
 &=\int_0^1s^{1/(2(n-1))-1}(1-s)^{-1/2}\dd s.
\end{align*}
In terms of the beta and gamma functions,
\[
 J_n=B\left(\frac{1}{2(n-1)},\frac12\right)
    =\frac{\sqrt\pi\,\Gamma(1/(2(n-1)))}
            {\Gamma(n/(2(n-1)))} .
\]
Together with $\omega_{n-2}=2\pi^{(n-1)/2}/\Gamma((n-1)/2)$,
this gives
\[
 c_n=\frac{2\pi^{(n-1)/2}}{\Gamma((n-1)/2)}
 \left(\frac{\Gamma(n/(2(n-1)))}
 {\sqrt\pi\,\Gamma(1/(2(n-1)))}\right)^{n-1}
 =\frac{2}{\Gamma((n-1)/2)}
 \left(\frac{\Gamma(n/(2(n-1)))}
 {\Gamma(1/(2(n-1)))}\right)^{n-1}.
\]
For $n=2$, $J_2=\pi$ and $\omega_0=2$, and hence $c_2=2/\pi$.
\end{remark}

Next we give a spherical oscillation inequality.

\begin{lemma}\label{lem:sphere}
For every $w\in W^{1,n}(\Sn)$ and $p,q\in\Sn$,
\begin{equation}\label{eq:sphere}
 \int_{\Sn}|\gradS w|^n\dd\sigma\geq c_n|w(p)-w(q)|^n.
\end{equation}
\end{lemma}

\begin{proof}
If $w(p)=w(q)$, there is nothing to prove. Let $m=w(q)-w(p)\ne0$ and put
\[
 v=\max\left\{0,\min\left\{1,\frac{w-w(p)}{m}\right\}\right\}.
\]
Then $v(p)=0$, $v(q)=1$ and
\[
 \int_{\Sn}|\gradS v|^n\dd\sigma \leq |m|^{-n}\int_{\Sn}|\gradS w|^n\dd\sigma.
\]
Hence it suffices to prove that the energy of $v$ is at least $c_n$. In what follows, let $w$ be the normalized function with $0\leq w\leq1$ and $w(p)=0, w(q)=1$.
If $q=-p$, the desired result follows from Lemma~\ref{lem:antipodal}. Otherwise, we use the polarization method in \cite{Dubinin}.
Let
\[
 h=\frac{p+q}{|p+q|},\quad
 \sigma_h(\zeta)=\zeta-2(\zeta\cdot h)h,\quad
 H^+=\{\zeta\in\Sn:\zeta\cdot h\geq0\}.
\]
Since $|p+q|^2=2(1+p\cdot q)>0$, we have $ p\cdot h=q\cdot h=\tfrac12|p+q|>0$ and hence $p,q\in H^+$. Moreover, we have
\begin{align*}
 \sigma_h(p)&=p-(p+q)=-q,\qquad
 \sigma_h(q)=q-(p+q)=-p.
\end{align*}
Define the polarization
\[
 w^P(\zeta)=
 \begin{cases}
 \min\{w(\zeta),w(\sigma_h\zeta)\},&\zeta\in H^+,\\
 \max\{w(\zeta),w(\sigma_h\zeta)\},&\zeta\notin H^+.
 \end{cases}
\]
The formulas agree on the equator where $\sigma_h\zeta=\zeta$.
The Sobolev chain rule for minima and maxima, and agreement of traces on the equator, give $w^P\in W^{1,n}(\Sn)$.
Write $f=w|_{H^+}$ and $g=w\circ\sigma_h|_{H^+}$.
The gradient identities (including the coincidence set a.e.) give
\begin{align*}
 \gradS\min(f,g)&=\mathbf1_{\{f\leq g\}}\gradS f+
                  \mathbf1_{\{f>g\}}\gradS g,\\
 \gradS\max(f,g)&=\mathbf1_{\{f\leq g\}}\gradS g+
                  \mathbf1_{\{f>g\}}\gradS f.
\end{align*}
As $\sigma_h$ is an isometry of the sphere,
\begin{align*}
 \int_{\Sn}|\gradS w^P|^n\dd\sigma
 &=\int_{H^+} \big(|\gradS\min(f,g)|^n
                    +|\gradS\max(f,g)|^n\big)\dd\sigma\\
 &=\int_{H^+} \big(|\gradS f|^n+|\gradS g|^n\big)\dd\sigma
 =\int_{\Sn}|\gradS w|^n\dd\sigma,
\end{align*}
\begin{gather*}
w^P(p)=\min\{w(p),w(-q)\}=0,\\
 w^P(-p)=\max\{w(-p),w(q)\}=1 .
\end{gather*}
Lemma~\ref{lem:antipodal} now proves \eqref{eq:sphere}.
\end{proof}

\section{Estimates for \texorpdfstring{$\lambda_D$}{lambda-D}}\label{sec:cylinder}

\subsection{The annular lower bound}
Fix $x\in D$. Translate coordinates so that $x=0$, and write
\[
 d=d_D(0),\quad  R=d/2,\quad  0<2r<R,\quad  L=\log\frac{R}{2r}=\log\frac{d}{4r}.
\]
Let $A_r=\{z\in D:2r<|z|<R\}$. Then $\overline{A_r}\subset D$. The logarithmic polar coordinates
\begin{equation*}
 z=2re^t\zeta,\quad (t,\zeta)\in\cyl_L=(0,L)\times\Sn,
\end{equation*}
identify $A_r$ with a product cylinder.

\begin{figure}[h]
\centering
\includegraphics[width=14cm]{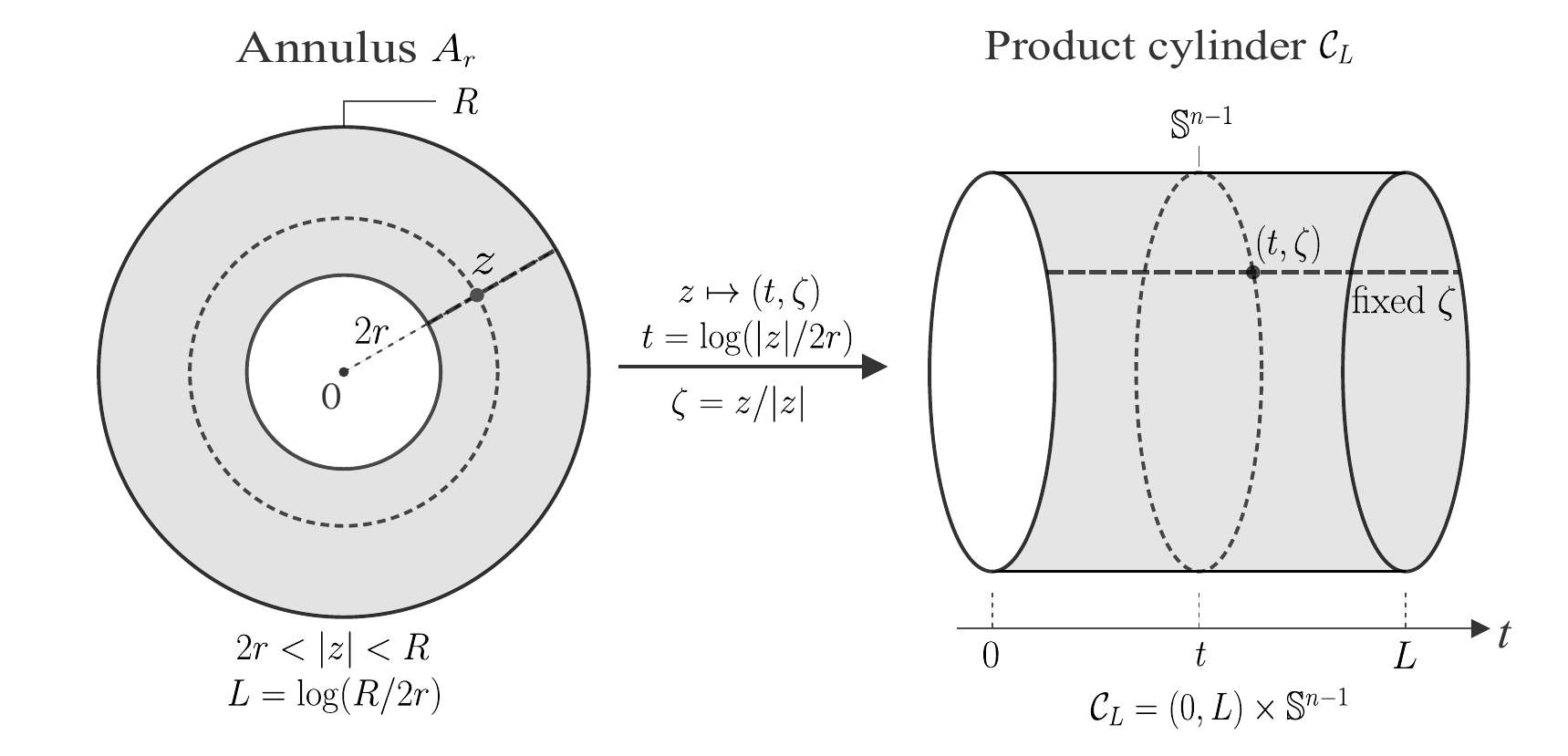}
\caption{The logarithmic polar coordinate transformation of the annulus $A_r$
onto the product cylinder $\cyl_L=(0,L)\times\Sn$.}\label{fig-logpolarcylinder}
\end{figure}

The pullback of the Euclidean metric is $(2re^t)^2$ times the standard product metric.
For $U\in\mathcal{H}(D)$, we use the notation
\[
 \widetilde U(t,\zeta)=U(2re^t\zeta),\quad  A=|\gradS\widetilde U|,\quad b=\partial_t\widetilde U.
\]
In these coordinates, we have
\begin{equation}\label{eq:cylenergy}
 \energy(U,A_r)=\int_{\cyl_L}(A^2+b^2)^{n/2}\dd t\dd\sigma.
\end{equation}
Indeed, putting $\rho=2re^t$,
\begin{gather*}
 \partial_t\widetilde U=\rho\,\partial_\rho U,\quad  \nabla U(\rho\zeta)=\rho^{-1}\big(b\zeta+\gradS\widetilde U\big),\\
 |\nabla U(\rho\zeta)|^n=\rho^{-n}(A^2+b^2)^{n/2},\\
 \dd z=\rho^{n-1}\dd\rho\dd\sigma=\rho^n\dd t\dd\sigma,\\
 |\nabla U|^n\dd z=(A^2+b^2)^{n/2}\dd t\dd\sigma.
\end{gather*}
The computation for smooth functions extends to the Sobolev class by the chain rule or by approximation on compact annuli.

\begin{lemma}[Annular energy lower bound]\label{lem:annular}
Let $0<s<R$ with $\overline{B(x,R)}\subset D$. Suppose $U\in\mathcal H(D)$ is $0$ on a set $E$ and $1$ on a set $F$,
where both sets meet every sphere $S(x,\rho)$, $s<\rho<R$. Then
\begin{equation}\label{eq:annular-energy}
 \int_{s<|z-x|<R}|\nabla U|^n\dd z\geq c_n\log\frac{R}{s}.
\end{equation}
More precisely, the integral of the angular $n$-energy alone in logarithmic coordinates is at least $c_n\log(R/s)$, see \eqref{eq:angularenergy}.
\end{lemma}

\begin{proof}
Apply logarithmic coordinates with inner radius $s$:
\[
 z=x+se^t\zeta,\quad 0<t<\log(R/s),\quad
 \widetilde U(t,\zeta)=U(x+se^t\zeta).
\]
For almost every $t$, Sobolev slicing gives a member of $W^{1,n}(\Sn)$ whose continuous representative equals the restriction of $U$.
Denote $E_t=E\cap S(x,se^t)$ and $F_t=F\cap S(x,se^t)$. Then $E_t,F_t\ne\varnothing$ and $E_t\cap F_t=\varnothing$.
By Lemma~\ref{lem:sphere} and \eqref{eq:cylenergy}, we have
\begin{align}
 \int_{s<|z-x|<R}|\nabla U|^n\,\dd z&=\int_{\cyl_L}(A^2+b^2)^{n/2}\dd t\dd\sigma\notag\\
 &\geq\int_{\cyl_L}A^{n}\dd t\dd\sigma\notag\\
 &=\int_0^{\log(R/s)}\int_{\Sn}|\gradS\widetilde U|^n\,\dd\sigma\,\dd t\notag\\
 &\geq c_n\log\frac{R}{s}.\label{eq:angularenergy}
\end{align}
\end{proof}

In terms of the modulus of curve families, the lower bound \eqref{eq:annular-energy} can be formulated as follows.
Let $E$ and $F$ be disjoint subsets of $D$, both meeting every sphere $S(x,\rho)$, $s<\rho<R$. Then
\begin{align*}
\Mod(\Delta(E\cap A, F\cap A; A))\geq c_n\log\frac{R}{s},
\end{align*}
where $A=A(x,s,R)$.  See also V\"ais\"al\"a \cite[Theorem 10.12]{Vaisala}.

\subsection{Localized changes of coordinates}

Next we define two homeomorphisms of $\Rn$, which are the identity outside $B(0,R)$. The first one takes $ru$ to $rv$ and the second one takes $ru$ to $aru$, $a>0$.

For $u,v\in\Sn$, choose a real skew-symmetric matrix $B$ with $Q=\exp B\in\operatorname{SO}(n)$, $Qu=v$, and operator norm $\|B\|\leq\pi$.
In fact, with $\theta=\arccos(u\cdot v)\in[0,\pi]$, take $B=0$ when $\theta=0$, and otherwise, put
\[
 w=\begin{cases}
 (v-(u\cdot v)u)/\sin\theta,&0<\theta<\pi,\\
 \text{any unit vector in }u^\perp,&\theta=\pi,
 \end{cases}
 \quad B=\theta(wu^{\mathsf T}-uw^{\mathsf T}).
\]
Then
\[
 Bu=\theta w,\quad Bw=-\theta u,\quad
 B|_{\{u,w\}^\perp}=0,\quad \|B\|=\theta,\quad
 e^Bu=\cos\theta\,u+\sin\theta\,w=v.
\]
Define
\begin{equation}
 Q_t=\exp((1-t/L)B),\quad 0\leq t\leq L,\quad
 T(z)=
 \begin{cases}
 Qz,&|z|\leq2r,\\
 Q_tz,&2r<|z|<R,\quad t=\log(|z|/(2r)),\\
 z,&|z|\geq R.
 \end{cases}
 \label{eq:rotationmap}
\end{equation}
Then $T(0)=0$ and $T(ru)=rv$.

\begin{figure}[h]
\centering
\includegraphics[width=12cm]{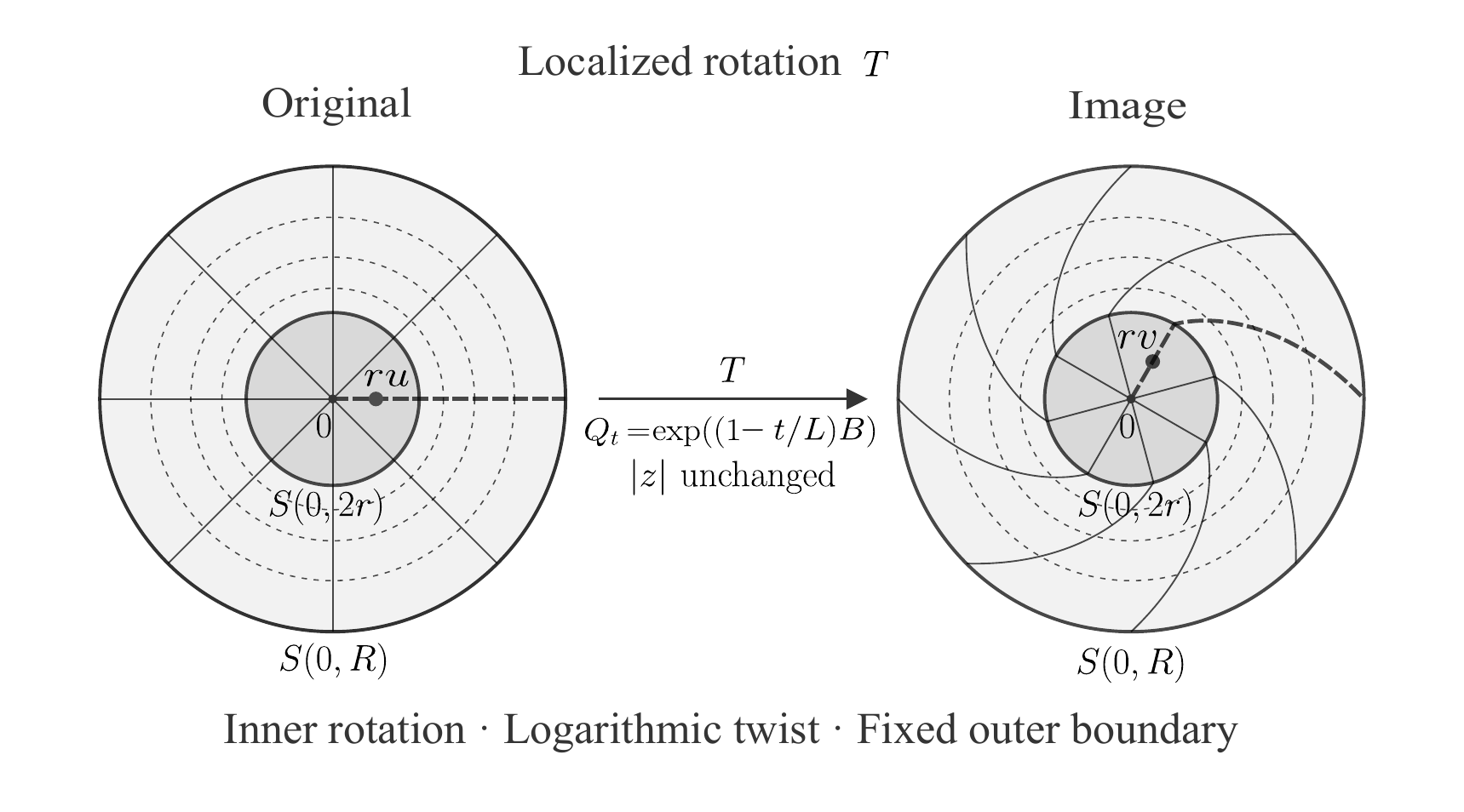}
\caption{The localized rotation $T$. The inner ball undergoes a rigid rotation, while the rotation angle decreases linearly with the logarithmic radial coordinate in the annulus. The outer boundary remains fixed.}\label{fig-rotation}
\end{figure}

For $a>0$, let $h=\log a$, suppose $L>|h|$, and set $\alpha=1-h/L$. Define
\begin{equation}\label{eq:scalemap}
 S_a(z)=
 \begin{cases}
 az,&|z|\leq2r,\\
 2r\exp(h+\alpha t)\zeta,&z=2re^t\zeta,\quad 0<t<L,\\
 z,&|z|\geq R.
 \end{cases}
\end{equation}
The map sends $B(0,2r)$ onto $B(0,2ar)$ and $A_r$ onto $\{z:2ar<|z|<R\}$. It fixes $0$ and sends $ru$ to $aru$.
Its inverse is the same construction with base radius $ar$ and scale $1/a$, whose cylinder length is $L-h$.

\begin{figure}[h]
\centering
\includegraphics[width=12cm]{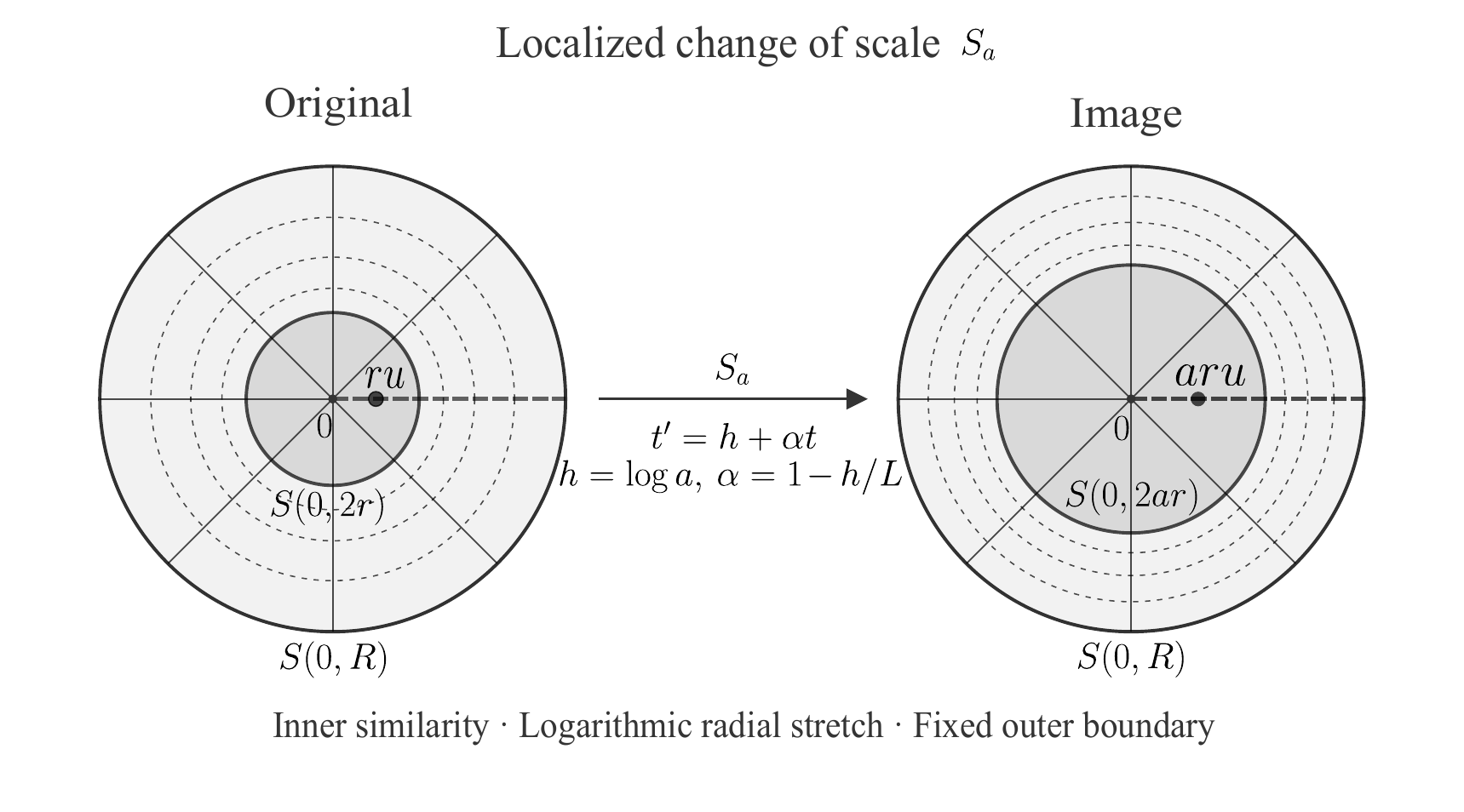}
\caption{The localized change of scale $S_a$. The inner ball is dilated by a factor $a$, while the logarithmic radial coordinate is transformed affinely in the annulus.
The outer boundary remains fixed.}\label{fig-scale}
\end{figure}

\begin{lemma}\label{lem:maps}
The transformations \eqref{eq:rotationmap} and \eqref{eq:scalemap} are bi-Lipschitz homeomorphisms of $\Rn$ with the global Lipschitz constants
\begin{gather}
 \operatorname{Lip}(T)=\operatorname{Lip}(T^{-1})=\ell(k_B)\leq\ell(\pi/L),\label{eq:lipT}\\
 \operatorname{Lip}(S_a)=M_a\max\{1,\alpha\}, \notag\\
 \operatorname{Lip}(S_a^{-1})=\frac{1}{m_a\min\{1,\alpha\}},  \label{eq:lipSinv}
\end{gather}
where $\operatorname{Lip}(F)=\sup_{z\ne w}|F(z)-F(w)|/|z-w|$,
\[
 k_B=\frac{\|B\|}{L},\quad
 \ell(k)=\frac{\sqrt{4+k^2}+k}{2},\quad
 m_a=\min\{1,a\},\quad M_a=\max\{1,a\}.
\]
\end{lemma}

\begin{proof}
Put $\rho=|z|$, $\zeta=z/\rho$ for $z\ne0$ and $P_\zeta=\zeta\zeta^{\mathsf T}$. On the annulus $A_r$,
\begin{gather}
 \nabla t=\rho^{-1}\zeta,\quad  Q_t'=-L^{-1}Q_t B,\quad  Q_t^{-1}Q_t'=-L^{-1}B,\notag\\
 DT(z)\xi=Q_t\xi+Q_t'\zeta\,(\zeta\cdot\xi)=Q_t(I+c\zeta^{\mathsf T})\xi,\quad  c=-L^{-1}B\zeta,\quad c\cdot\zeta=0. \label{eq:DT}
\end{gather}
Let $k_\zeta=|c|\leq k_B$. If $k_\zeta>0$, in the orthonormal basis $(\zeta,c/k_\zeta)$ of their span, $I+c\zeta^{\mathsf T}$ has matrix
\[
 M=\begin{pmatrix}1&0\\ k_\zeta&1\end{pmatrix},\quad
 M^{\mathsf T}M=\begin{pmatrix}1+k_\zeta^2&k_\zeta\\k_\zeta&1\end{pmatrix}.
\]
Its restriction to the orthogonal complement is the identity. Thus
\begin{gather*}
 \det(M^{\mathsf T}M-\mu I)=\mu^2-(2+k_\zeta^2)\mu+1,\\
 \mu_\pm=1+\frac{k_\zeta^2}{2} \pm\frac{k_\zeta}{2}\sqrt{k_\zeta^2+4},\\
 \sqrt{\mu_+}=\ell(k_\zeta),\quad  \sqrt{\mu_-}=\ell(k_\zeta)^{-1}.
\end{gather*}
The formulas also hold for $k_\zeta=0$. Consequently
\begin{gather}
 \|DT(z)\|=\|(DT(z))^{-1}\|=\ell(k_\zeta),\quad   \det DT(z)=1,\label{eq:DTnorm}\\
 (I+c\zeta^{\mathsf T})^{-1}=I-c\zeta^{\mathsf T}. \notag
\end{gather}
The inverse map is $T^{-1}(\rho\zeta)=\rho Q_t^{-1}\zeta$ on the annulus, and its derivative at $T(z)$ equals $(DT(z))^{-1}$.
On the inner and outer regions the derivative of $T$ is $Q$ and $I$, respectively. Both have norm and inverse norm $1$.

For $S_a$, let $S_a(\rho\zeta)=F(\rho)\zeta$. On the annulus,
\begin{align*}
 F(\rho)&=2ar\left(\frac{\rho}{2r}\right)^\alpha,\qquad
 g(\rho)=\frac{F(\rho)}{\rho}
       =\exp\!\left(h\left(1-\frac{t}{L}\right)\right),\notag\\
 F'(\rho)&=\alpha g(\rho),\qquad
 m_a\leq g(\rho)\leq M_a,\qquad
 F(2r)=2ar,\quad F(R)=R .
\end{align*}
In particular, $F'(\rho)>0$. Together with the inner and outer definitions this gives a strictly increasing homeomorphism of $[0,\infty)$ onto itself.
Differentiating the radial map,
\begin{gather}
 DS_a(z)=g(\rho)\big(I+(\alpha-1)P_\zeta\big),\notag\\
 \det DS_a(z)=\alpha\,g(\rho)^n,\quad \|DS_a(z)\|=g(\rho)\max\{1,\alpha\}, \notag\\
 (DS_a(z))^{-1}=g(\rho)^{-1}\big(I+(\alpha^{-1}-1)P_\zeta\big),\notag\\
 \|(DS_a(z))^{-1}\|=g(\rho)^{-1}\max\{1,\alpha^{-1}\}.\label{eq:DSnorm}
\end{gather}
The radial singular value is $\alpha g(\rho)$, and the $n-1$ tangential singular values are $g(\rho)$.
In the inner and outer regions, the derivatives are $aI$ and $I$, respectively.
The inverse radial profile on the image annulus is
\[
 F^{-1}(s)=2r\left(\frac{s}{2ar}\right)^{1/\alpha},
 \qquad 2ar<s<R.
\]
Equivalently, its logarithmic parameters are $h'=-h$, $L'=L-h$, $\alpha'=1+h/(L-h)=1/\alpha$.

Let $G$ denote one of the mappings $T,S_a,T^{-1},S_a^{-1}$. On a line segment $[z,w]$, the mapping is piecewise smooth,
with at most four intersections with the interface spheres. Consequently
\[
 |G(w)-G(z)|\leq
 \int_0^1|DG(z+s(w-z))(w-z)|\dd s
 \leq\left(\sup_{\text{smooth pieces}}\|DG\|\right)|w-z|.
\]
Conversely, each derivative norm on a smooth piece is bounded by $\operatorname{Lip}(G)$, by taking directional difference quotients.
For $T$, $\sup_{\zeta\in\Sn}|B\zeta|=\|B\|$; for $S_a$, $g$ approaches $a$ and $1$ at the two interfaces.
Therefore, equations \eqref{eq:DTnorm} and \eqref{eq:DSnorm} give the exact constants \eqref{eq:lipT}--\eqref{eq:lipSinv}.
\end{proof}

Both maps $T$ and $S_a$ fix $\Rn\setminus B(0,R)$ and map $B(0,R)$ onto itself.
Since $\overline{B(0,R)}\subset D$, $G(D)=D$. They extend by the identity near $\partial_{\Rbar}D$,
so boundary paths retain their boundary endpoint. A homeomorphism preserves relative closedness, connectedness and noncompactness.
For $V=U\circ G^{-1}$,
\[
 V(G(z))=U(z),\qquad  \nabla V(G(z))=(DG(z))^{-\mathsf T}\nabla U(z),
\]
\begin{align*}
 \energy(V,D)&=\int_D|(DG(z))^{-\mathsf T}\nabla U(z)|^n|\det DG(z)|\dd z\notag\\
             &\leq\big(\operatorname{Lip}(G^{-1})\operatorname{Lip}(G)\big)^n\energy(U,D)<\infty.
\end{align*}
The chain rule is understood a.e., and  the composition is continuous.
If $U\in\classA(E,F;D)$, then $V|_{G(E)}=0$, $V|_{G(F)}=1$ and $0\leq V\leq1$, hence $V\in\classA(G(E),G(F);D)$.

\subsection{Two-sided logarithmic estimates}

\begin{proposition}\label{prop:leading}
There is a constant $C_0=C_0(n)$ such that for every proper domain $D$, $x\in D$, $u\in\Sn$, and $r>0$ with $L=\log(d_D(x)/(4r))\geq1$,
\begin{equation*}
 c_nL\leq\lambda_D(x,x+ru)\leq c_nL+C_0.
\end{equation*}
Equivalently,
\begin{equation}\label{eq:leading2}
 \lambda_D(x,x+ru)=c_n\log\frac{d_D(x)}r+O_n(1)
\end{equation}
as $r/d_D(x)\to0$, uniformly in $D,x,u$. An explicit choice of $C_0(n)$ is given by \eqref{eq:constantC0}.
\end{proposition}

\begin{proof}
Translate $x$ to $0$ and put $R=d_D(x)/2=d/2$ as before.  The lower bound is Lemma~\ref{lem:annular}, since the two plates cross the annulus.
In the relative-continuum formulation, we take the infimum over potentials and plates. In the path formulation,
we first use \eqref{eq:capmod} on sufficiently large compact initial trajectories, pass to the limit by \eqref{eq:exhaust}, and then take the infimum over paths.

To prove the upper bound, choose $z_0\in\partial D$ with $|z_0|=d$ and put $e=-z_0/d$. The segment
\[
 P_0=\{-\rho e:0\leq\rho<d\}
\]
is a boundary path from $0$ to $z_0$. Put
\[
 d_+=\inf\{\rho>0:\rho e\notin D\},\quad
 P_1=\{\rho e:r\leq\rho<d_+\},
\]
where $d_+=\infty$ if the set in the infimum is empty. Since $d_+\geq d$, the second set is a path from $re$ to its  first exit point or to infinity.
Both trajectories are also connected relative continua of $D$, and they are disjoint.

Using the function $w_e$ in \eqref{eq:we}, we define a function $V$ on $\Rn$ as follows. For $z=\rho\zeta\ne0$,  let
\begin{equation*}
 V(z)=
 \begin{cases}
 0,&0<\rho\leq r/2,\\
 \chi_-(\rho)w_e(\zeta),&r/2<\rho<r,\\
 w_e(\zeta),&r\leq\rho\leq d,\\
 1-\chi_+(\rho)(1-w_e(\zeta)),&d<\rho<2d,\\
 1,&\rho\geq2d,
 \end{cases}
\end{equation*}
and set $V(0)=0$, where
\[
 \chi_-(\rho)=\frac{\log(2\rho/r)}{\log2},\quad
 \chi_+(\rho)=\frac{\log(2d/\rho)}{\log2}
\]
on the corresponding transition intervals. The formulas agree on their interfaces.
The function is continuous, belongs to $W^{1,n}_{\mathrm{loc}}(\Rn)$, and has gradient in $L^n(\Rn)$.
It is $0$ on $P_0$ and $1$ on $P_1$.

Set $q=\log2$ and use the logarithmic radial variable $t$. On the inner and outer transition annuli, respectively,
\begin{gather*}
 A_{V,-}=\chi_-|\gradS w_e|,\qquad  A_{V,+}=\chi_+|\gradS w_e|,\notag\\
 b_{V,-}=q^{-1}w_e,\qquad  b_{V,+}=-\partial_t\chi_+(1-w_e)=q^{-1}(1-w_e),\notag\\
 \partial_t\chi_-=q^{-1},\qquad  \partial_t\chi_+=-q^{-1}.
\end{gather*}
The two logarithmic intervals, denoted by $I_-$ and $I_+$, both have length $q$. By a linear change of variable,
\[
 \int_{I_\pm}\chi_\pm^n\dd t
 =q\int_0^1 s^n\dd s=\frac{q}{n+1}.
\]
By \eqref{eq:cylenergy} and Lemma~\ref{lem:antipodal}, we now have
\begin{gather*}
 \energy(V,\{r<|z|<d\})=\int_{\log r}^{\log d}\int_{\Sn}|\gradS w_e|^n\dd\sigma\dd t
 =c_n\log(d/r),\\
 \int_{I_-}\int_{\Sn} A_{V,-}^n\dd\sigma\dd t=\int_{I_+}\int_{\Sn} A_{V,+}^n\dd\sigma\dd t
 =\frac{q c_n}{n+1},
\end{gather*}
\begin{align*}
 \int_{I_-}\int_{\Sn}|b_{V,-}|^n\dd\sigma\dd t
 +\int_{I_+}\int_{\Sn}|b_{V,+}|^n\dd\sigma\dd t
 &=q^{1-n}\int_{\Sn}\big(w_e^n+(1-w_e)^n\big)\dd\sigma\\
 &\leq q^{1-n}\omega_{n-1}.
\end{align*}
Here $w_e^n+(1-w_e)^n\leq w_e+(1-w_e)=1$. For nonnegative $p$ and $q_1$, $(p^2+q_1^2)^{n/2}\leq 2^{n/2-1}(p^n+q_1^n)$. Thus
\begin{gather*}
 \sum_{\pm}\int_{I_\pm\times\Sn}(A_{V,\pm}^2+b_{V,\pm}^2)^{n/2}\dd t\dd\sigma\leq C_{\mathrm{tr}}(n),\notag\\
 C_{\mathrm{tr}}(n):=2^{n/2-1}\left(\frac{2q c_n}{n+1}+\omega_{n-1}q^{1-n}\right).
\end{gather*}
Consequently,
\begin{equation*}
 \energy(V,\Rn)\leq c_n\log(d/r)+C_{\mathrm{tr}}(n).
\end{equation*}

To estimate $\lambda_D(0,ru)$, let $T$ be as in \eqref{eq:rotationmap} with $Qe=u$. Since $V(\rho\zeta)=w_e(\zeta)$ for $2r<\rho<R$, we have by \eqref{eq:DT}
\[
 \widetilde{V\circ T^{-1}}(t,Q_t\zeta)=w_e(\zeta),\qquad
 \left|\partial_t\widetilde{V\circ T^{-1}}(t,Q_t\zeta)\right|
 \leq \frac{\pi}{L}|\gradS w_e(\zeta)|.
\]
Angular energy is unchanged by $Q_t$. The mean value theorem, for $0\leq s\leq\pi^2$ and $n\geq2$, gives
\[
 (1+s)^{n/2}-1
 =\frac n2\int_0^s(1+t)^{n/2-1}\dd t
 \leq\frac n2(1+\pi^2)^{n/2-1}s.
\]
Therefore, for $L\geq1$,
\begin{align*}
 \energy(V\circ T^{-1},A_r)-\energy(V,A_r)
 &\leq c_n L\left[\left(1+\frac{\pi^2}{L^2}\right)^{n/2}-1\right]\\
 &\leq \frac{C_{\mathrm{tw}}(n)}{L},\\
 C_{\mathrm{tw}}(n)&:=\frac n2 c_n\pi^2(1+\pi^2)^{n/2-1}.
\end{align*}
On $B(0,2r)$ and $\Rn\setminus B(0,R)$ the energy is unchanged. Since $\log(d/r)=L+\log4$,
\begin{align}
 \energy(V\circ T^{-1},D)
 &\leq \energy(V\circ T^{-1},\Rn)\notag\\
 &\leq c_n L+c_n\log4+C_{\mathrm{tr}}(n)+C_{\mathrm{tw}}(n)/L\notag\\
 &\leq c_nL+C_0(n),\notag\\
 C_0(n)&:=c_n\log4+C_{\mathrm{tr}}(n)+C_{\mathrm{tw}}(n).
 \label{eq:constantC0}
\end{align}
By Lemma~\ref{lem:maps}, the transported function is admissible for the transported plates through $0$ and $ru$.
For the relative-continuum definition, it is directly a test potential. For the path definition, use it on compact initial trajectories and pass to the limit by \eqref{eq:exhaust}.
This proves the upper bound. In particular,
\[
 -c_n\log4\leq\lambda_D(x,x+ru)-c_n\log(d/r)
 \leq C_0(n)-c_n\log4,
\]
which implies \eqref{eq:leading2}.
\end{proof}

\subsection{An estimate for the radial energy}

Fix $D,x=0,r,u$ as above and let $0<\ee\leq1$. For the relative-continuum formulation, choose plates with capacity at most $\lambda_D(0,ru)+\ee$
and an admissible potential of energy at most that capacity plus $\ee$. For the path formulation, choose paths with joining modulus at most $\lambda_D(0,ru)+\ee$.
For their compact initial trajectories $E_j,F_j$, choose admissible potentials $U_j$ with
\begin{equation}\label{eq:exhaustUj}
 \energy(U_j,D)\leq\capn(E_j,F_j;D)+\ee\leq\lambda_D(0,ru)+2\ee .
\end{equation}
For all sufficiently large $j$, both compact initial trajectories cross the whole annulus $A_r$.
In either setting we obtain continuous Sobolev potentials $U$ satisfying
\begin{equation}\label{eq:near}
 \energy(U,D)\leq\lambda_D(0,ru)+2\ee\leq c_nL+C_0(n)+2.
\end{equation}
In the path case, the estimates below hold for all sufficiently large $j$, with constants independent of $j$.
Thus at the end we can use \eqref{eq:exhaust}.

\begin{lemma}\label{lem:excess}
For a potential $U$ in \eqref{eq:near}, let
\[
 A=|\gradS\widetilde U|,\qquad b=\partial_t\widetilde U,\qquad
 W=(A^2+b^2)^{(n-2)/2}
\]
on $\cyl_L$, with $W=1$ for $n=2$.
With $C_*=C_*(n):=C_0(n)+2$,
\begin{gather}
 c_nL\leq\int_{\cyl_L}(A^2+b^2)^{n/2}\dd t\dd\sigma\leq c_nL+C_*,\label{eq:E}\\
 \int_{\cyl_L}\big((A^2+b^2)^{n/2}-A^n\big)\dd t\dd\sigma\leq C_*,\label{eq:excess}\\
 \int_{\cyl_L}|b|^n\dd t\dd\sigma\leq C_*,
 \quad \int_{\cyl_L}Wb^2\dd t\dd\sigma\leq C_*, \label{eq:radial}\\
 \int_{\cyl_L}WA^2\dd t\dd\sigma\leq c_nL+C_*. \label{eq:angular}
\end{gather}
\end{lemma}

\begin{proof}
Put
\[
 E=\int_{\cyl_L}(A^2+b^2)^{n/2}\dd t\dd\sigma,\quad
 E_{\mathrm{ang}}=\int_{\cyl_L} A^n\dd t\dd\sigma.
\]
By Lemma~\ref{lem:annular} and \eqref{eq:near}, we have
\[
c_nL\leq E_{\mathrm{ang}}\leq E\leq \energy(U,D)\leq c_nL+C_*,
\]
from which  \eqref{eq:E} and \eqref{eq:excess} follow.

The inequalities
\begin{gather*}
 |b|^n\leq(A^2+b^2)^{n/2}-A^n,\\
 Wb^2=(A^2+b^2)^{n/2}-WA^2\leq (A^2+b^2)^{n/2}-A^n,
\end{gather*}
together with \eqref{eq:excess}, yield \eqref{eq:radial}.

For \eqref{eq:angular},
\begin{align*}
  \int_{\cyl_L}WA^2\dd t\dd\sigma
 &=\int_{\cyl_L}((A^2+b^2)^{n/2}-Wb^2)\dd t\dd\sigma\\
 &=E-\int_{\cyl_L}Wb^2\dd t\dd\sigma\leq c_nL+C_*.
\end{align*}
\end{proof}

Note that the right-hand side of \eqref{eq:radial} does not contain $L$.
We shall use this fact in estimating the changes of energy in the next section.

\section{Rotation and change of scale}\label{sec:deform}

We turn to the estimates of the energies of $U\circ T^{-1}$ and $U\circ S_a^{-1}$,
where $T$ and $S_a$ are as in \eqref{eq:rotationmap} and \eqref{eq:scalemap}, respectively.
All unlabelled cylinder integrals in this section are taken over $\cyl_L$ with respect to $\dd t\dd\sigma$.

\subsection{An auxiliary inequality}

\begin{lemma}\label{lem:pointwise}
Let $n\geq2$, $A\geq0$, $b,\delta\in\R$, and suppose $|\delta|\leq kA$, where $0\leq k\leq1$.
Then
\begin{equation*}
 \begin{split}
 &\left|(A^2+(b+\delta)^2)^{n/2}-(A^2+b^2)^{n/2}\right|\\
 &\hspace{1cm}\leq K_nW\big(kA|b|+k^2A^2\big),
 \end{split}
\end{equation*}
where $W=(A^2+b^2)^{(n-2)/2}$, with $W=1$ for $n=2$, and
\[
 K_n=n\,3^{(n-2)/2}.
\]
\end{lemma}
\begin{proof}
For $n=2$,
\[
 |(b+\delta)^2-b^2|\leq2|b||\delta|+\delta^2
 \leq2(kA|b|+k^2A^2).
\]
For $n>2$ put $G(s)=(A^2+s^2)^{n/2}$. Since $|\delta|\leq A$, for $0\leq t\leq1$,
\[
 A^2+(b+t\delta)^2\leq A^2+2b^2+2\delta^2
 \leq3(A^2+b^2).
\]
Using $G'(s)=ns(A^2+s^2)^{(n-2)/2}$, we have
\begin{align*}
 |G(b+\delta)-G(b)|
 &\leq n|\delta|\int_0^1 |b+t\delta|
      (A^2+(b+t\delta)^2)^{(n-2)/2}\dd t\\
 &\leq K_n W|\delta|\int_0^1(|b|+t|\delta|)\dd t\\
 &=K_n W\left(|b||\delta|+\tfrac12\delta^2\right)\\
 &\leq K_n W(kA|b|+k^2A^2).
\end{align*}
If $A=b=0$, then $\delta=0$ and the assertion is immediate.
\end{proof}

\subsection{Rotation}
Let $T$ be the map \eqref{eq:rotationmap}, and set $U^T=U\circ T^{-1}$. On the cylinder the coordinate change is $(t,\zeta)\mapsto(t,Q_t\zeta)$,
which preserves the product volume element $\dd t\dd\sigma$.

\begin{lemma}\label{lem:rotationenergy}
Suppose that $U$ satisfies the estimates of Lemma~\ref{lem:excess} and that $L\geq\pi$. Then
\begin{equation}\label{eq:rotenergy}
 |\energy(U^T,D)-\energy(U,D)|
 \leq C_{\mathrm{rot}}(n)L^{-1/2},
\end{equation}
where
\begin{equation}\label{eq:Crot}
 C_{\mathrm{rot}}(n):=K_n\left(
 \pi\sqrt{(c_n+C_*)C_*}+\pi^2(c_n+C_*)\right).
\end{equation}
\end{lemma}
\begin{proof}
In logarithmic coordinates,
\[
 \widetilde{U^T}(t,\zeta')=\widetilde U(t,Q_t^{-1}\zeta').
\]
For fixed $t$, the map $Q_t$ is an isometry of $\Sn$ and hence the length of the angular gradient is unchanged.
Differentiating with respect to $t$ while keeping $\zeta'$ fixed and then putting $\zeta'=Q_t\zeta$, we get
\[
 \partial_t\widetilde{U^T}(t,Q_t\zeta)=b+\delta,\qquad
 \delta=\left\langle\gradS\widetilde U(t,\zeta), -Q_t^{-1}Q_t'\zeta\right\rangle .
\]
Indeed, differentiating $Q_t^{-1}Q_t=I$ gives $(Q_t^{-1})'=-Q_t^{-1}Q_t'Q_t^{-1}$, and hence
\[
 \left.\partial_t(Q_t^{-1}\zeta')\right|_{\zeta'=Q_t\zeta} =-Q_t^{-1}Q_t'\zeta.
\]
This vector is tangent to the sphere, and
\begin{equation*}
 Q_t^{-1}Q_t'=-L^{-1}B,\qquad
 |Q_t^{-1}Q_t'\zeta|\leq\frac{\|B\|}{L}\leq\frac{\pi}{L}.
\end{equation*}
In particular,
\[
 \delta=L^{-1}\langle\gradS\widetilde U,B\zeta\rangle,
 \qquad |\delta|\leq k_B A\leq k A,\quad k=\pi/L\leq1 .
\]
These identities hold a.e.\ by the Sobolev chain rule.

The product volume element is unchanged by the rotation, since its differential in logarithmic coordinates is block triangular with diagonal blocks $1$
and the orthogonal map $Q_t$ on tangent spaces. Hence
\[
 \energy(U^T,A_r)=\int_{\cyl_L}(A^2+(b+\delta)^2)\!^{n/2}\dd t\dd\sigma.
\]
Using Lemma~\ref{lem:pointwise}, the Cauchy--Schwarz inequality and \eqref{eq:radial}--\eqref{eq:angular}, we obtain
\begin{align*}
 |\energy(U^T,A_r)-\energy(U,A_r)|
 &\leq K_n\left(k\int WA|b|+k^2\int WA^2\right)\notag\\
 &\leq K_n\left[
 k\left(\int WA^2\right)^{1/2}
   \left(\int Wb^2\right)^{1/2}
 +k^2\int WA^2\right]\notag\\
 &\leq K_n\left[
 \frac{\pi}{L}\sqrt{(c_nL+C_*)C_*}
 +\frac{\pi^2}{L^2}(c_nL+C_*)\right].
\end{align*}
For $L\geq\pi>1$, $c_nL+C_*\leq(c_n+C_*)L$ and $L^{-1}\leq L^{-1/2}$. Thus the last expression is at most $C_{\mathrm{rot}}(n)L^{-1/2}$ by \eqref{eq:Crot}.
On $B(0,2r)$ the change is orthogonal and outside $B(0,R)$ it is the identity. The energy on these two regions is unchanged, proving \eqref{eq:rotenergy}.
\end{proof}

\begin{proposition}\label{prop:rotation}
For $L=\log(d_D(x)/(4r))\geq\pi$,
\begin{equation}\label{eq:rotation}
 |\lambda_D(x,x+ru)-\lambda_D(x,x+rv)|
 \leq C_{\mathrm{rot}}(n)L^{-1/2}\qquad(u,v\in\Sn).
\end{equation}
\end{proposition}

\begin{proof}
Translate $x$ to $0$ and choose the near-minimizing potentials described in \eqref{eq:near}, for the pair $0$ and $ru$.
For the relative-continuum definition, Lemmas~\ref{lem:maps} and \eqref{eq:near} give
\[
 \lambda_D(0,rv)
 \leq\energy(U^T,D)\leq \energy(U,D)+C_{\mathrm{rot}}(n)L^{-1/2}
 \leq\lambda_D(0,ru)+2\ee+C_{\mathrm{rot}}(n)L^{-1/2}.
\]

For the path definition, choose a pair of full boundary paths whose joining modulus is at most $\lambda_D(0,ru)+\ee$.
Choose compact initial traces $E_j,F_j$ and their admissible potentials $U_j$ as in \eqref{eq:near}.
For every sufficiently large $j$, the same energy bound holds for $U_j^T$. Consequently
\[
 \Mod(\Delta(T(E_j),T(F_j);D))\leq\lambda_D(0,ru)+2\ee+C_{\mathrm{rot}}(n)L^{-1/2}.
\]
By \eqref{eq:exhaust}, the modulus of the joining family for the transformed full paths satisfies the same inequality.
These full paths are admissible for the pair $0,rv$. Thus the identical one-sided inequality for $\lambda_D$ follows in the path formulation.

Let $\ee\downarrow0$ and interchange $u,v$ to obtain the reverse inequality. This proves \eqref{eq:rotation}.
\end{proof}

\subsection{Change of scale}
We next estimate the change in energy when $ru$ is replaced by $aru$, $a>0$. Let $H_0\geq0$ and suppose $|\log a|\leq H_0$.
Put
\[
 h=\log a,\qquad\alpha=1-h/L,\qquad L\geq2H_0+2.
\]
Then $\alpha\in(1/2,3/2)$ and $L-h> L/2$. The radial change of coordinates in \eqref{eq:scalemap} is given by
\[
 t'=h+\alpha t,\qquad\zeta'=\zeta,
\]
where $t'$ is measured from the original inner radius $2r$. The inner boundary $t=0$ is mapped to $t'=h$ and the outer boundary $t=L$ to $t'=h+\alpha L=L$.
Thus, with logarithmic coordinate $\widehat t=t'-h$ measured from $2ar$,
\[
 \widehat t=\alpha t,\qquad 0<\widehat t<L-h.
\]
Therefore, the length of the new cylinder is $L-h$.

\begin{lemma}\label{lem:scaleenergy}
Suppose that $U$ satisfies the estimates of Lemma~\ref{lem:excess}. Then
\begin{equation}\label{eq:scaleenergy}
 \left|\energy(U\circ S_a^{-1},D)-\energy(U,D)+c_n\log a\right|
 \leq C_{\mathrm{sc}}(n)\frac{|\log a|}{L},
\end{equation}
where
\begin{equation*}
 C_{\mathrm{sc}}(n):=(1+3n\,2^n)C_*.
\end{equation*}
\end{lemma}

\begin{proof}
Let $A,b,W$ be the original cylinder quantities and $E=\energy(U,A_r)$ as before. On the annulus we have $t'=h+\alpha t$ and $\zeta'=\zeta$.
For fixed $t'$, the angular variables are unchanged, so the angular gradient has length $A$. Since $t=(t'-h)/\alpha$, the chain rule gives
\begin{gather*}
 \frac{\partial t'}{\partial t}=\alpha,\quad \dd t'\dd\sigma'=\alpha\dd t\dd\sigma,\notag\\
 \partial_{t'}\widetilde{U\circ S_a^{-1}} =\partial_t\widetilde U\,\frac{\partial t}{\partial t'} =\alpha^{-1}b,
\end{gather*}
whence
\begin{equation*}
 E'=\energy(U\circ S_a^{-1},S_a(A_r))
 =\alpha\int_{\cyl_L}(A^2+b^2/\alpha^2)^{n/2}\dd t\dd\sigma .
\end{equation*}
Let $\Phi(\beta)=(A^2+b^2/\beta^2)^{n/2}$. Then $\Phi'(\beta)=-n\beta^{-3}b^2(A^2+b^2/\beta^2)^{(n-2)/2}$.  For $\beta\in(1/2,3/2)$, since
$\beta^{-3}\leq8$ and $A^2+b^2/\beta^2\leq4(A^2+b^2)$, we have
\begin{align*}
|\Phi'(\beta)|\leq n\,2^{n+1}Wb^2 .
\end{align*}
Consequently, since $|\alpha-1|=|h|/L$ and $\alpha<3/2$,
\begin{align*}
 |E'-\alpha E|
 &=\left|\alpha\int_{\cyl_L}\int_1^\alpha\Phi'(\beta)\dd\beta\dd t\dd\sigma\right| \notag\\
 &\leq3n\,2^n|\alpha-1|\int_{\cyl_L}Wb^2\dd t\dd\sigma\notag\\
 &\leq 3n\,2^n C_*\frac{|h|}{L}.
\end{align*}
Write $E=c_n L+\eta$ with $0\leq\eta\leq C_*$ by \eqref{eq:E}. Then
\begin{align*}
 E'-E+c_nh
 &=(E'-\alpha E)+(\alpha-1)(c_nL+\eta)+c_nh\\
 &=(E'-\alpha E)-\frac{h\eta}{L}
\end{align*}
and
\begin{align*}
 |E'-E+c_nh|
 &\leq|E'-\alpha E|+\frac{|h|\eta}{L}\\
 &\leq(3n\,2^n+1)C_*\frac{|h|}{L}
 =C_{\mathrm{sc}}(n)\frac{|h|}{L}.
\end{align*}
On $B(0,2r)$, the transformation is the similarity $z\mapsto az$, so the change of variables $z'=az$ gives
\[
 \int_{B(0,2ar)}|\nabla(U\circ S_a^{-1})(z')|^n\dd z'
 =\int_{B(0,2r)}a^{-n}|\nabla U(z)|^n a^n\dd z
 =\energy(U,B(0,2r)).
\]
Outside $B(0,R)$, the map is the identity. Therefore, the difference of the full-domain energies equals $E'-E$, and this proves \eqref{eq:scaleenergy}.
\end{proof}

\begin{proposition}\label{prop:scale}
For each $H_0\geq0$, set $L_1(H_0)=4H_0+4$. If $|\log a|\leq H_0$ and $L\geq L_1(H_0)$, then
\begin{equation*}
 \big|\lambda_D(x,x+aru)-\lambda_D(x,x+ru)+c_n\log a\big|\leq 2C_{\mathrm{sc}}(n)\frac{|\log a|}{L}.
\end{equation*}
\end{proposition}

\begin{proof}
Translate $x$ to $0$ and let $U$ be a potential as in \eqref{eq:near}. In the relative-continuum formulation,
by Lemma~\ref{lem:scaleenergy} and the definition of $\lambda_D$ we have
\begin{align}
 \lambda_D(0,aru)&\leq\energy(U\circ S_a^{-1},D)\notag\\
 &\leq\energy(U,D)-c_nh +C_{\mathrm{sc}}(n)|h|/L \notag\\
 &\leq\lambda_D(0,ru)-c_nh +C_{\mathrm{sc}}(n)|h|/L+2\ee .\label{eq:scaleone}
\end{align}
For the path formulation, let $E_j,F_j$ and $U_j$ be as in \eqref{eq:exhaustUj}. For all sufficiently large $j$,
\begin{align*}
 \Mod(\Delta(S_a(E_j),S_a(F_j);D))
 &\leq\energy(U_j\circ S_a^{-1},D)\\
 &\leq\lambda_D(0,ru)-c_nh
          +C_{\mathrm{sc}}(n)|h|/L+2\ee .
\end{align*}
Letting $j\to\infty$ and using \eqref{eq:exhaust}, we obtain the same upper bound for the modulus of the joining family of the transformed paths.
Since $S_a(0)=0$ and $S_a(ru)=aru$, these paths may be used in the definition of $\lambda_D(0,aru)$.
We thus obtain the same upper bound as in \eqref{eq:scaleone}. Since $\ee>0$ is arbitrary, in either case we have
\[
 \lambda_D(0,aru)-\lambda_D(0,ru)
 \leq -c_nh+C_{\mathrm{sc}}(n)|h|/L .
\]

Now apply the one-sided estimate in the reverse direction with base radius $ar$ and factor $1/a$.
The cylinder length is $L'=L-h$ and the logarithmic scale is $-h$. The choice $L\geq4H_0+4$ gives
\[
 L-h\geq L-H_0\geq3H_0+4\geq2H_0+2,\qquad L-h\geq L/2.
\]
Thus
\[
 \lambda_D(0,ru)-\lambda_D(0,aru)
 \leq c_nh+C_{\mathrm{sc}}(n)\frac{|h|}{L-h}.
\]
Combining the two inequalities we get
\begin{align*}
 -C_{\mathrm{sc}}(n)\frac{|h|}{L-h}
 &\leq\lambda_D(0,aru)-\lambda_D(0,ru)+c_nh
 \leq C_{\mathrm{sc}}(n)\frac{|h|}{L},\\
 |\lambda_D(0,aru)-\lambda_D(0,ru)+c_nh|
 &\leq C_{\mathrm{sc}}(n)\frac{|h|}{\min\{L,L-h\}}
 \leq2C_{\mathrm{sc}}(n)\frac{|h|}{L}.
\end{align*}
\end{proof}

\section{Proofs of the main theorems}\label{sec:proofmain}

\subsection{Proof of Theorem~\ref{thm:asymptotic}}
Let
\begin{align}
 H_0&=\max\{|\log a_-|,|\log a_+|\},\notag\\
 L_0(n,a_-,a_+)&=\max\{4H_0+4,H_0+\pi\},\label{eq:mainconstants}\\
 C(n,a_-,a_+)&=2C_{\mathrm{sc}}(n)H_0 +\sqrt2\,C_{\mathrm{rot}}(n).\notag
\end{align}
For $h=\log a$ and $L\geq L_0$, we have
\[
 L-h\geq L-H_0\geq\pi,\qquad ar=\frac{d}4 e^{-(L-h)}<\frac{d}{4},\qquad L-h\geq L/2.
\]
Applying Proposition \ref{prop:rotation} with $L\to L-h$ and $r\to ar$ and Proposition \ref{prop:scale}, we obtain
\begin{align*}
 &|\lambda_D(x,x+arv)-\lambda_D(x,x+ru)+c_nh|\\
 &\quad\leq|\lambda_D(x,x+arv)-\lambda_D(x,x+aru)|\\
 &\qquad\quad+|\lambda_D(x,x+aru)-\lambda_D(x,x+ru)+c_nh|\\
 &\quad\leq C_{\mathrm{rot}}(n)(L-h)^{-1/2}
                  +2C_{\mathrm{sc}}(n)|h|/L\\
 &\quad\leq\sqrt2\,C_{\mathrm{rot}}(n)L^{-1/2}
                  +2C_{\mathrm{sc}}(n)H_0L^{-1}\\
 &\quad\leq C(n,a_-,a_+)L^{-1/2}.
\end{align*}
When $v=u$, the first difference is zero, giving the bound $2C_{\mathrm{sc}}(n)H_0 L^{-1}$ in \eqref{eq:radialintro}.
\hfill$\square$

\subsection{Proof of Theorem~\ref{thm:main}}
Fix $x\in D$. Put $x'=f(x)$, $d=d_D(x)$ and $d'=d_{D'}(x')$. For each $0<r<d$ choose $y_r,z_r\in S(x,r)$ such that
\[
 |f(y_r)-x'|=L_f(x,r)=:t_r,\qquad
 |f(z_r)-x'|=l_f(x,r)=:s_r.
\]
Continuity of $f$ implies $t_r,s_r\to0$, and injectivity gives $0<s_r\leq t_r$. Define $a_r=t_r/s_r\geq1$.
We shall prove that $a_r\to1$ as $r\to0$.

\smallskip
First we show that the quotient $a_r$ is bounded independently of $r$. For $r>0$ sufficiently small, the three numbers
\[
 L_r=\log\frac d{4r},\qquad
 L_t'=\log\frac{d'}{4t_r},\qquad
 L_s'=\log\frac{d'}{4s_r}
\]
are at least $1$. Proposition~\ref{prop:leading} gives
\begin{gather*}
 \lambda_D(x,y_r)=c_nL_r+e_y,\quad \lambda_D(x,z_r)=c_nL_r+e_z,\\
 \lambda_{D'}(x',f(y_r))=c_nL_t'+e_t',\quad \lambda_{D'}(x',f(z_r))=c_nL_s'+e_s',
\end{gather*}
where $e_y,e_z,e_t',e_s'\in[0,C_0]$. Since $f$ is a $\lambda$-isometry,
we have $\lambda_D(x,y_r)=\lambda_{D'}(x',f(y_r))$ and then $c_n(L_t'-L_r)=e_y-e_t'$ which implies
\begin{equation*}
\left|c_n\log\frac{d'r}{d t_r}\right|=c_n|L_t'-L_r|\leq C_0.
\end{equation*}
Similarly, we have
\begin{equation}\label{eq:radiuscomparison2}
\left|c_n\log\frac{d'r}{d s_r}\right|=c_n|L_s'-L_r|\leq C_0 .
\end{equation}
Exponentiating the last two inequalities, we obtain
\begin{align*}
 e^{-C_0/c_n}
 &\leq\frac{d'r}{dt_r},\ \frac{d'r}{ds_r}
 \leq e^{C_0/c_n},\\
 e^{-C_0/c_n}\frac{d'}d r
 &\leq s_r\leq t_r\leq e^{C_0/c_n}\frac{d'}d r .
\end{align*}
Consequently
\begin{align*}
 0\leq\log a_r
 &=\log\frac{t_r}{s_r}
 =\log\frac{d'}{4s_r}-\log\frac{d'}{4t_r}\\
 &=L_s'-L_t'
 \leq |L_s'-L_r|+|L_t'-L_r|
 \leq\frac{2C_0}{c_n}.
\end{align*}
Define
\begin{equation*}
 H_n:=2C_0/c_n,\qquad A_n:=e^{H_n},\qquad 1\leq a_r\leq A_n .
\end{equation*}

Next we estimate the difference of the values of $\lambda_D$ at the two pairs of points.
Since $y_r$ and $z_r$ lie on the same Euclidean sphere, Proposition~\ref{prop:rotation} gives
\begin{equation}\label{eq:domainosc}
 |\lambda_D(x,y_r)-\lambda_D(x,z_r)|
 \leq C_{\mathrm{rot}}(n)L_r^{-1/2}.
\end{equation}
By \eqref{eq:radiuscomparison2}, $|L_s'-L_r|\leq C_0/c_n$. In particular, if
\[
 L_r\geq\max\left\{\pi,2C_0/c_n,L_0(n,1,A_n)+C_0/c_n\right\},
\]
where $L_0(n,1,A_n)$ denotes the threshold in \eqref{eq:mainconstants}, then $L_s'\geq L_r/2$ and $L_s'\geq L_0(n,1,A_n)$.
Write
\[
 f(z_r)=x'+s_ru_r,\qquad
 f(y_r)=x'+a_rs_rv_r,\qquad u_r,v_r\in\Sn .
\]
The quantities in Theorem~\ref{thm:asymptotic}, applied in $D'$ at $x'$, are now the radius $s_r$,
the scale factor $a_r$, the directions $u_r$ and $v_r$, and the logarithmic length $L_s'$.
Since $1\leq a_r\leq A_n$ and $L_s'\geq L_0(n,1,A_n)$, we have
\begin{equation}\label{eq:targetosc}
 |\lambda_{D'}(x',f(y_r))-\lambda_{D'}(x',f(z_r))
                +c_n\log a_r|
 \leq C(n,1,A_n)(L_s')^{-1/2}.
\end{equation}

We are now in a position to estimate the linear dilatation. By the isometry condition \eqref{eq:isometry}, we have
\[
 \lambda_{D'}(x',f(y_r))-\lambda_{D'}(x',f(z_r))
 =\lambda_D(x,y_r)-\lambda_D(x,z_r).
\]
In particular, writing
$\Delta_r=\lambda_D(x,y_r)-\lambda_D(x,z_r)$, we have
\begin{align*}
 c_n\log a_r
 &= (\Delta_r+c_n\log a_r)-\Delta_r\\
 &\leq |\Delta_r+c_n\log a_r|+|\Delta_r|.
\end{align*}
Hence by \eqref{eq:domainosc} and \eqref{eq:targetosc}
\begin{equation*}
 \begin{split}
 0\leq\log a_r
 &\leq c_n^{-1}\big(C_{\mathrm{rot}}(n)L_r^{-1/2}
                  +C(n,1,A_n)(L_s')^{-1/2}\big)\\
 &\leq C_H(n)L_r^{-1/2},\\
 C_H(n)&:=\frac{C_{\mathrm{rot}}(n)+\sqrt2\,C(n,1,A_n)}{c_n}
 =\frac{3C_{\mathrm{rot}}(n)+2\sqrt2\,C_{\mathrm{sc}}(n)H_n}{c_n}.
 \end{split}
\end{equation*}
Since $L_r=\log(d/(4r))\to\infty$ as $r\to0$, we obtain
\begin{align*}
 1\leq H(x,f)
 &=\limsup_{r\to0}\frac{L_f(x,r)}{l_f(x,r)}
 =\limsup_{r\to0}a_r\\
 &\leq\lim_{r\to0}\exp\left(
           \frac{C_H(n)}{\sqrt{\log(d/(4r))}}\right)=1 .
\end{align*}
Since $x\in D$ is arbitrary, $H(f)=1$ and Theorem~\ref{thm:main} follows from the metric characterization of quasiconformality.
\hfill$\square$

%\section*{Acknowledgments}

\end{document}